\documentclass[11pt]{amsart}
\usepackage[margin=1.1in]{geometry}
\usepackage{amsmath,amssymb,amsthm}
\usepackage{enumitem}

\newtheorem{theorem}{Theorem}[section]
\newtheorem{proposition}[theorem]{Proposition}
\newtheorem{lemma}[theorem]{Lemma}

\newtheorem{conjecture}[theorem]{Conjecture}
\theoremstyle{definition}
\newtheorem{definition}[theorem]{Definition}
\newtheorem{example}[theorem]{Example}
\newtheorem{remark}[theorem]{Remark}

\newcommand{\G}{\mathcal{G}}
\newcommand{\Go}{\mathcal{G}^{(0)}}
\newcommand{\Ind}{\operatorname{Ind}}
\newcommand{\Ann}{\operatorname{Ann}}

\begin{document}

\title[Two counterexamples to Exel's Effros--Hahn conjecture]{Two counterexamples to Exel's Effros--Hahn conjecture\\ for ample groupoid algebras}

\author{\'Alvaro Otero S\'anchez}
\address{Departamento de Matem\'aticas, Universidad de Almer\'ia, Spain}
\email{aos073@ual.es}

\subjclass[2020]{16S99, 22A22, 16N20, 16D60}
\keywords{Steinberg algebra, ample groupoid, Effros--Hahn conjecture, primitive ideal, Jacobson radical, lamplighter group}

\begin{abstract}
Exel conjectured that every primitive ideal of the algebra of an ample groupoid is the annihilator of a module induced from a simple module over an isotropy group algebra. It is known that the conjecture holds when the base ring is Artinian and the isotropy groups satisfy a finiteness condition. We show that neither of these hypotheses can be removed. The conjecture fails over $K[[t]]$ for the principal groupoid of the odometer, and over a field of characteristic $p$ for a transformation groupoid of the lamplighter group $C_p\wr\mathbb Z$.
\end{abstract}

\maketitle

\setcounter{section}{-1}
\section{Introduction}

Among the various generalizations of group algebras, Steinberg algebras have proven to be one of the most useful in recent years. Given a commutative ring with unit $R$ and an ample groupoid $\G$, Steinberg \cite{St10} introduced an $R$-algebra $R\G$---now called the Steinberg algebra of $\G$---that unifies group algebras, inverse semigroup algebras, and Leavitt path algebras, among others. A natural problem is therefore to describe the ideals of $R\G$ in terms of the groupoid $\G$, a question that has attracted significant attention.

The origin of the problem that we study can be found in the theory of C$^*$-algebras. The classical Effros--Hahn conjecture \cite{EH} says that every primitive ideal of the crossed product of a commutative C$^*$-algebra by an amenable group is induced from a primitive ideal of the algebra of an isotropy group. This conjecture was proved by Gootman and Rosenberg \cite{GR}, and later it was extended to groupoids by Renault \cite{Re} and by Ionescu and Williams \cite{IW}. In 2014, at the PARS meeting in Gramado, Exel proposed the following algebraic analogue for Steinberg algebras, see \cite{St21}.

\begin{conjecture}[Exel]\label{conj:Exel}
Every primitive ideal of $R\G$ is of the form $\Ann(\Ind_x(V))$ for some unit $x$ and some simple module $V$ over the isotropy group algebra $R\G_x$.
\end{conjecture}

There is a lot of evidence for this conjecture. Indeed, Steinberg proved in \cite{St21} that every ideal of $R\G$ is an intersection of annihilators of induced modules, and that every primitive ideal is the annihilator of a single induced module. So the question was whether the inducing module can be taken simple. In the same paper, Steinberg proved the conjecture when every isotropy algebra $R\G_x$ is a left max ring. In particular, the conjecture holds when $R$ is Artinian and every isotropy group is finite, or locally finite abelian with the orders of its elements invertible modulo the Jacobson radical of $R$ \cite[Corollary~9]{St21}. Moreover, the conjecture is known for Leavitt path algebras and for ultragraph Leavitt path algebras \cite{DGN}, and for Steinberg algebras over additively idempotent semifields \cite{Nam}. Versions for groupoid algebras with coefficients in a sheaf and for twisted Steinberg algebras can be found in \cite{CGS} and \cite{DEP}. So the natural question is whether the hypotheses of the theorem of Steinberg are really needed.

In this paper we prove that it is the case, and as a consequence that Conjecture~\ref{conj:Exel} does not hold in general. First of all, we take the transformation groupoid $\mathbb Z\ltimes\mathbb Z_p$ of the odometer and the power series ring $K[[t]]$ over a field $K$. This groupoid is principal, so all its isotropy groups are trivial, and the only hypothesis that fails is that the base ring is Artinian. We prove that $K[[t]](\mathbb Z\ltimes\mathbb Z_p)$ has a primitive ideal which is not the annihilator of a module induced from a simple isotropy module. Then we take a field $K$ of characteristic $p$, and we let the lamplighter group $C_p\wr\mathbb Z$ act on $\mathbb Z_p$ through the odometer. Now the base ring is a field and every isotropy group is the locally finite abelian group $\bigoplus_{\mathbb Z}C_p$, so the only hypothesis that fails is that the orders of the elements are invertible in $K$. Again, we prove that the algebra of this groupoid has a primitive ideal which is not the annihilator of a module induced from a simple isotropy module. In addition, we show that in this second example the Jacobson radical of the algebra is zero.

The proofs are elementary, and the idea is the following. Every module induced from a simple isotropy module is annihilated by a certain ideal, which only depends on the radicals of the isotropy algebras. If Exel's conjecture holds, then this ideal must be contained in the Jacobson radical of $R\G$. In both examples we find an element $f$ of this ideal such that $1-f$ has no left inverse, and therefore $f$ is not in the radical.

The remainder of this paper is organized as follows. In Section~\ref{sec:prelim} we recall the definitions of ample groupoids, of their algebras and of induced modules. In Section~\ref{sec:obstruction} we present the obstruction that we use and the common structure of our two examples. In Section~\ref{sec:principal} we study the principal groupoid over $K[[t]]$, and in Section~\ref{sec:lamplighter} the lamplighter groupoid. Finally, in Section~\ref{sec:final} we discuss some open questions.

\section{Preliminaries}\label{sec:prelim}

In this section we recall the definitions and the results that we need about ample groupoids, their algebras and the Jacobson radical. For the rest of the paper, let $R$ be a commutative ring with unit.

To define the Steinberg algebras we need to introduce some basic concepts about groupoids, for which we follow the conventions of \cite{St10}.

\begin{definition}
A \emph{groupoid} $\G$ is a small category in which every arrow is an isomorphism. Its set of units, that is, of identity arrows, will be denoted by $\Go$. The \emph{domain} and \emph{range} maps $d, r \colon \G \to \Go$ are given by
\[
d(\gamma) = \gamma^{-1}\gamma \quad \text{and} \quad r(\gamma) = \gamma\gamma^{-1}\qquad\text{for all } \gamma \in \G,
\]
and the product $\alpha\beta$ of two elements $\alpha, \beta \in \G$ is defined if and only if $d(\alpha) = r(\beta)$.
\end{definition}

For example, a group $\Gamma$ is a groupoid with a single unit, and a set $X$ is a groupoid in which every arrow is a unit. In general, a groupoid can be understood as a set of points, the units, together with invertible arrows between them.

We will work with groupoids that have a topology compatible with the product and the inversion.

\begin{definition}
A \emph{topological groupoid} is a groupoid $\G$ endowed with a topology such that the multiplication and inversion maps are continuous, where the set of composable pairs carries the induced topology. We will say that a topological groupoid $\G$ is \emph{locally compact} if its topology is locally compact and $\Go$ with the induced topology is locally compact and Hausdorff. A locally compact groupoid $\G$ is \emph{\'etale} if the domain map $d \colon \G \to \Go$ is a local homeomorphism.
\end{definition}

All the groupoids in this paper are Hausdorff. Moreover, we will work with a particular class of \'etale groupoids, whose unit space has many compact open sets.

\begin{definition}
An \emph{ample groupoid} is an \'etale groupoid $\G$ whose unit space $\Go$ is a locally compact Hausdorff space with a basis of compact open sets.
\end{definition}

Now we can recall the algebra associated to an ample groupoid.

\begin{definition}
Let $\G$ be an ample groupoid. The \emph{groupoid algebra}, or \emph{Steinberg algebra}, $R\G$ is the set of locally constant functions $\G \to R$ with compact support, with the pointwise sum and the convolution product
\[
(f * g)(\gamma) = \sum_{\alpha\beta = \gamma} f(\alpha)\, g(\beta).
\]
\end{definition}

Note that the elements of  $R\G$ take finitely many values. Moreover, it is known that, if $\Go$ is compact, then $R\G$ is unital, and its unit is the characteristic function $1_{\Go}$ of $\Go$ \cite{St10}. For example, if $\G$ is a discrete group $\Gamma$, then $R\G$ is the group algebra $R\Gamma$, since every function with finite support is locally constant, and the convolution product is the product of the group algebra.

\begin{definition}
Let $x \in \Go$. The \emph{isotropy group} of $\G$ at $x$ is
\[
\G_x = \{\gamma \in \G \mid d(\gamma) = r(\gamma) = x\}.
\]
We will say that $\G$ is \emph{principal} if all its isotropy groups are trivial.
\end{definition}

Our counterexamples are groupoids that arise from the action of a group on a topological space, which we recall now.

\begin{definition}\label{def:TransformationGroupoid}
Let $\Lambda$ be a discrete group acting by homeomorphisms on a compact totally disconnected Hausdorff space $X$. The \emph{transformation groupoid} $\Lambda\ltimes X$ is the set $\Lambda\times X$ with
\[
d(\lambda,x)=x,\qquad r(\lambda,x)=\lambda x,\qquad (\mu,\lambda x)(\lambda,x)=(\mu\lambda,x).
\]
\end{definition}

In categorical terms, the arrow $(\lambda,x)$ goes from the point $x$ to the point $\lambda x$. It is well known that $\Lambda\ltimes X$ is ample and Hausdorff \cite{St10}. Its unit space is $\{1\}\times X$, which we identify with $X$, and the isotropy group at $x$ is the stabilizer of $x$ in $\Lambda$. For $\lambda\in\Lambda$ we write $\delta_\lambda$ for the characteristic function of $\{\lambda\}\times X$. Note that $\delta_\mu*\delta_\lambda=\delta_{\mu\lambda}$, since every arrow $(\mu\lambda,x)$ factors in a unique way as $(\mu,\lambda x)(\lambda,x)$. In particular, $\delta_1=1_{\Go}$ is the unit of $R(\Lambda\ltimes X)$.

The space that we use in our examples is the ring of $p$-adic integers, with the action of $\mathbb Z$ by translations.

\begin{example}\label{ex:odometer}
Let $p$ be a prime and let $\mathbb Z_p$ be the ring of $p$-adic integers, which is a compact totally disconnected space, and let $\tau\colon \mathbb Z_p\to \mathbb Z_p$ be the \emph{odometer}, that is, $\tau(x)=x+1$. The group $\mathbb Z$ acts on $\mathbb Z_p$ through $\tau$, and this action is free, since $x+n=x$ implies that $n=0$ and, as a result, $\mathbb Z\ltimes \mathbb Z_p$ is a principal groupoid. Moreover, the action is minimal, that is, every orbit $x+\mathbb Z$ is dense in $\mathbb Z_p$, since $\mathbb Z$ is dense in $\mathbb Z_p$.
\end{example}

Now we recall the induced modules, which are the modules that appear in Conjecture~\ref{conj:Exel}.

\begin{definition}
Let $x\in\Go$, and let $L_x=d^{-1}(x)=\{\gamma\in \G \mid d(\gamma)=x\}$ be the set of arrows with domain $x$. The free $R$-module $RL_x$ with basis $L_x$ is a left $R\G$-module via the action given, for $f\in R\G$ and $\gamma\in L_x$, by
\[
f\cdot\gamma=\sum_{\substack{\alpha\in \G \\ d(\alpha)=r(\gamma)}}f(\alpha)\,\alpha\gamma,
\]
and it is a right $R\G_x$-module through the product of $\G$. For a left $R\G_x$-module $V$, the \emph{induced module} is
\[
\Ind_x(V)=RL_x\otimes_{R\G_x}V.
\]
\end{definition}

By \cite[Proposition~7.19]{St10}, see also \cite[Theorem~2]{St21}, the module $\Ind_x(V)$ is simple whenever $V$ is simple.

\begin{example}
If $\G$ is a group $\Gamma$, then $L_x=\Gamma$ and $\Ind_x(V)\cong V$. On the other hand, if $\G$ is principal, then $R\G_x=R$, the arrows of $L_x$ are in bijection with the orbit of $x$, and $\Ind_x(V)$ is the direct sum of copies of $V$ indexed by the orbit of $x$, on which $f\in R\G$ acts as a matrix indexed by the orbit.
\end{example}

Finally, we recall some standard facts about the Jacobson radical $J(S)$ of a unital ring $S$, see \cite{La}. Recall that an ideal of $S$ is \emph{primitive} if it is the annihilator of a simple left $S$-module, and that $J(S)$ is the intersection of all the primitive ideals of $S$. If $a\in J(S)$, then $1-a$ is invertible, and every nil ideal of $S$ is contained in $J(S)$. Moreover, if $a\in S$ and $1-a$ has no left inverse, then the left ideal $S(1-a)$ is proper, so it is contained in a maximal left ideal $L$. In that case $a$ does not annihilate the simple module $S/L$, since $1-a\in L$ gives $a\cdot(1+L)=1+L\neq0$.

We will also use the following two notions, which appear in the theorem of Steinberg. A ring $S$ is a \emph{left max ring} if every nonzero left $S$-module has a maximal submodule. An ideal $I$ of $S$ is \emph{left T-nilpotent} if for every sequence $a_1,a_2,\dots$ of elements of $I$ there is $n$ such that $a_1a_2\cdots a_n=0$. For example, every nilpotent ideal is left T-nilpotent, and every left T-nilpotent ideal is nil.

\section{The obstruction}\label{sec:obstruction}

In this section we present the general argument that we use to disprove the conjecture, and we describe the common structure of our two examples. The following lemma is the only general fact that we need.

\begin{lemma}\label{lem:key}
Let $\G$ be an ample groupoid with compact unit space and let $f\in R\G$. Suppose that $f$ annihilates every module $\Ind_x(V)$ with $x$ a unit and $V$ a simple $R\G_x$-module, and that $1-f$ has no left inverse in $R\G$. Let $L$ be a maximal left ideal of $R\G$ containing $R\G(1-f)$. Then the primitive ideal $\Ann(R\G/L)$ is not of the form $\Ann(\Ind_x(V))$ with $V$ simple.
\end{lemma}

\begin{proof}
Since $1-f$ has no left inverse, the last fact recalled in Section~\ref{sec:prelim} shows that $f\notin\Ann(R\G/L)$. However, by hypothesis $f$ lies in every $\Ann(\Ind_x(V))$ with $V$ simple. Therefore $\Ann(R\G/L)\neq\Ann(\Ind_x(V))$ for every unit $x$ and every simple $R\G_x$-module $V$.
\end{proof}

Therefore, if there is such an element $f$, then Conjecture~\ref{conj:Exel} does not hold for $R\G$. As a result, to find a counterexample it is enough to find such an element. To do so, we need two more lemmas, which describe the algebras of the groupoids that we use.

For the rest of the paper, let $\tau$ be the odometer on $\mathbb Z_p$ of Example~\ref{ex:odometer}. Let $\Gamma$ be a group and let $\sigma$ be an automorphism of $\Gamma$. Let $\Lambda=\Gamma\rtimes_\sigma\mathbb Z$ be the semidirect product of $\Gamma$ and $\mathbb Z$. We write $u$ for the generator of $\mathbb Z$, written multiplicatively, so that $ugu^{-1}=\sigma(g)$ for $g\in\Gamma$. Consider the action of $\Lambda$ on $\mathbb Z_p$ induced by the quotient map $\Lambda\to\mathbb Z$, so that $\Gamma$ acts trivially and $u$ acts as $\tau$. Now we can define $\G=\Lambda\ltimes \mathbb Z_p$ as the transformation groupoid of Definition~\ref{def:TransformationGroupoid}. Since the action of $\mathbb Z$ is free, the isotropy group at every unit $x\in\Go$ is $\Gamma\times\{x\}$, which we identify with $\Gamma$.

Let $R(\Gamma\times \mathbb Z_p)$ be the set of elements of $R\G$ supported on $\Gamma\times \mathbb Z_p$. Since $\Gamma$ acts trivially, an element $a\in R(\Gamma\times \mathbb Z_p)$ can be seen as a locally constant function $a\colon \mathbb Z_p\to R\Gamma$, given by $a(x)=\sum_{g\in\Gamma}a(g,x)\,g$. Under this identification, the product of $R(\Gamma\times \mathbb Z_p)$ is the pointwise product in $R\Gamma$. For example, for $g\in\Gamma$ the element $\delta_g$ is the constant function with value $g$. We extend $\sigma$ to an automorphism of $R\Gamma$, which we also denote by $\sigma$.

\begin{lemma}\label{lem:structure}
In the situation above, the following holds.
\begin{enumerate}[label=(\alph*)]
\item $R\G$ is unital, $\delta_u$ is invertible with inverse $\delta_{u^{-1}}$, and every element of $R\G$ can be written in a unique way as a finite sum $\sum_ka_k\delta_u^k$ with $a_k\in R(\Gamma\times \mathbb Z_p)$.
\item For $a\in R(\Gamma\times \mathbb Z_p)$ we have that $\bigl(\delta_u a\,\delta_u^{-1}\bigr)(x)=\sigma\bigl(a(\tau^{-1}x)\bigr)$ for every $x\in \mathbb Z_p$. In particular, $\delta_u\delta_g\delta_u^{-1}=\delta_{\sigma(g)}$ for $g\in\Gamma$, or equivalently $\delta_u\delta_g=\delta_{\sigma(g)}\delta_u$.
\end{enumerate}
\end{lemma}

\begin{proof}
(a) The unit space $\mathbb Z_p$ is compact, so $R\G$ is unital, and $\delta_u\delta_{u^{-1}}=\delta_1=\delta_{u^{-1}}\delta_u$. The map $\Lambda\to\mathbb Z$ gives a locally constant cocycle on $\G$, and therefore a $\mathbb Z$-grading of $R\G$, whose component of degree $k$ is the set of functions supported on $\Gamma u^k\times \mathbb Z_p$. Every arrow of $\Gamma u^k\times \mathbb Z_p$ factors in a unique way as $(gu^k,x)=(g,\tau^kx)(u^k,x)$ with $g\in\Gamma$. Hence the component of degree $k$ is $R(\Gamma\times \mathbb Z_p)\delta_u^k$, and the map $a\mapsto a\delta_u^k$ is injective on $R(\Gamma\times \mathbb Z_p)$, since $\delta_u$ is invertible. Finally, the sets $\Gamma u^k\times \mathbb Z_p$ with $k\in\mathbb Z$ form a partition of $\G$ into open sets. Since the elements of $R\G$ have compact support, the support of each of them meets only finitely many of these sets, so the sum is finite.

(b) Let $g\in\Gamma$ and $x\in\mathbb Z_p$. By the definition of the convolution product, $\bigl(\delta_u a\,\delta_u^{-1}\bigr)(g,x)$ is the sum of the values $\delta_u(\alpha)\,a(\beta)\,\delta_{u^{-1}}(\gamma)$ over all the factorizations $(g,x)=\alpha\beta\gamma$. Such a value is nonzero only if $\gamma=(u^{-1},x)$, $\beta=(g',\tau^{-1}x)$ with $g'\in\Gamma$, and $\alpha=(u,\tau^{-1}x)$, because $\Gamma$ acts trivially on $\mathbb Z_p$. In that case $\alpha\beta\gamma=(ug'u^{-1},x)=(\sigma(g'),x)$, so the only factorization of $(g,x)$ that contributes is the one with $g'=\sigma^{-1}(g)$. Therefore $\bigl(\delta_u a\,\delta_u^{-1}\bigr)(g,x)=a(\sigma^{-1}(g),\tau^{-1}x)$, and seeing both sides as functions $\mathbb Z_p\to R\Gamma$ we get that
\[
\bigl(\delta_u a\,\delta_u^{-1}\bigr)(x)=\sum_{g\in\Gamma}a\bigl(\sigma^{-1}(g),\tau^{-1}x\bigr)\,g=\sum_{g'\in\Gamma}a(g',\tau^{-1}x)\,\sigma(g')=\sigma\bigl(a(\tau^{-1}x)\bigr).
\]
In particular, taking $a=\delta_g$, we get that $\delta_u\delta_g\delta_u^{-1}=\delta_{\sigma(g)}$ for $g\in\Gamma$.
\end{proof}

Note that conjugation by $\delta_u$ shifts the points of $\mathbb Z_p$ via the odometer while acting on the isotropy by $\sigma$. This is the feature that our examples exploit.

\begin{lemma}\label{lem:annihilate}
Let $g\in\Gamma$ and $f=\delta_u-\delta_{gu}$. Let $x$ be a unit and let $V$ be a left $R\Gamma$-module such that $(1-h)V=0$ for every $h$ in the normal subgroup of $\Lambda$ generated by $g$. Then $f$ annihilates $\Ind_x(V)$.
\end{lemma}

\begin{proof}
The arrows with domain $x$ are the pairs $(\lambda,x)$ with $\lambda\in\Lambda$, and $(\lambda,x)(h,x)=(\lambda h,x)$ for $h\in\Gamma$. Let $v\in V$. By the definition of the action, we have that
\[
f\cdot\bigl((\lambda,x)\otimes v\bigr)=(u\lambda,x)\otimes v-(gu\lambda,x)\otimes v .
\]
Note that $gu\lambda=u\lambda\,h$ with $h=(u\lambda)^{-1}g(u\lambda)$, and $h$ lies in $\Gamma$, since $\Gamma$ is normal in $\Lambda$. Then $(gu\lambda,x)=(u\lambda,x)(h,x)$, and moving $h$ across the tensor product we get that
\[
f\cdot\bigl((\lambda,x)\otimes v\bigr)=(u\lambda,x)\otimes(1-h)v=0.\qedhere
\]
\end{proof}

\section{A principal groupoid over a local ring}\label{sec:principal}

In this section we show that the hypothesis that the base ring is Artinian cannot be removed from the theorem of Steinberg, even for principal groupoids. For the rest of the section, let $K$ be a field, and take $\Gamma$ trivial in Section~\ref{sec:obstruction}. Then $\Lambda=\mathbb Z$ and $\G=\mathbb Z\ltimes \mathbb Z_p$ is the principal groupoid of Example~\ref{ex:odometer}. All the isotropy algebras are equal to $K[[t]]$. Recall that $K[[t]]$ is a local ring with maximal ideal $tK[[t]]$, so every simple $K[[t]]$-module $V$ is isomorphic to $K[[t]]/tK[[t]]\cong K$. In particular, $t$ acts as zero on every simple isotropy module.

\begin{theorem}\label{thm:A}
Let $K$ be a field and let $\G=\mathbb Z\ltimes\mathbb Z_p$ be the transformation groupoid of the odometer. Then Conjecture~\ref{conj:Exel} does not hold for $K[[t]]\G$. That is, $K[[t]]\G$ has a primitive ideal which is not the annihilator of $\Ind_x(V)$ for any unit $x$ and any simple $K[[t]]$-module $V$.
\end{theorem}

\begin{proof}
Let $f=t\,\delta_u\in K[[t]]\G$. First of all, we show that $f$ annihilates every module induced from a simple isotropy module. To do so, let $x$ be a unit, $\lambda\in\mathbb Z$ and $v\in K$. Since $\delta_u$ is the characteristic function of $\{u\}\times\mathbb Z_p$, the only arrow $\alpha\in\G$ with $d(\alpha)=r(\lambda,x)=\lambda x$ on which $\delta_u$ does not vanish is $\alpha=(u,\lambda x)$. Therefore, by the definition of the action of $K[[t]]\G$ on $K[[t]]L_x$ and of the product of $\G$, we have that
\[
f\cdot(\lambda,x)=\sum_{d(\alpha)=\lambda x}t\,\delta_u(\alpha)\,\alpha(\lambda,x)=t(u,\lambda x)(\lambda,x)=t(u\lambda,x).
\]
Since $\G$ is principal, we have that $K[[t]]\G_x=K[[t]]$, so moving $t$ across the tensor product in $\Ind_x(V)=K[[t]]L_x\otimes_{K[[t]]}V$ we get that
\[
f\cdot\bigl((\lambda,x)\otimes v\bigr)=\bigl(t(u\lambda,x)\bigr)\otimes v=(u\lambda,x)\otimes tv=0,
\]
since $t$ acts as zero on $V\cong K$.

Now we prove that $1-f$ has no left inverse. Suppose that $h(1-f)=1$, and write $h=\sum_{k=m}^{M}h_k\delta_u^k$ with $h_k\in K[[t]](\Gamma\times \mathbb Z_p)$, $h_m\neq0$ and $h_M\neq 0$, as in Lemma~\ref{lem:structure}. Since $t$ is a constant, it commutes with $\delta_u$, so $h_k\delta_u^k\cdot t\delta_u=t\,h_k\delta_u^{k+1}$. Therefore
\[
1= h(1-f)=\sum_{k=m}^{M}h_k\delta_u^k-\sum_{k=m}^{M}t\,h_k\delta_u^{k+1}.
\]
The component of lowest degree is $h_m\delta_u^m$, and it must be equal to the component of the same degree of $1$, so $m=0$ and $h_0=1$. In the same way, the component of highest degree, which is $-t\,h_M\delta_u^{M+1}$, must vanish. However, $h_M$ is a nonzero function $\mathbb Z_p\to K[[t]]$ and $t$ is not a zero divisor in $K[[t]]$, so $t\,h_M\neq0$, which is a contradiction. Finally, we conclude with Lemma~\ref{lem:key}.
\end{proof}

Note that the components of degree $k$ with $1\le k\le M$ give $h_k=t\,h_{k-1}$, so a left inverse of $1-f$ would have to be $\sum_{k\ge0}t^k\delta_u^k$, which is not a finite sum. Therefore, $1-f$ is invertible in a completion of $K[[t]]\G$, but not in $K[[t]]\G$ itself. This is the reason why the conjecture fails. The powers of $t$ never vanish, because $tK[[t]]$ is not nilpotent, and the groupoid moves each power of $t$ to a different degree.

\section{The lamplighter groupoid}\label{sec:lamplighter}

In this section we show that the hypothesis on the isotropy groups cannot be removed from the theorem of Steinberg, even when the base ring is a field. For the rest of the section, let $K$ be a field of characteristic $p>0$, let $\Gamma=\bigoplus_{i\in\mathbb Z}C_p$, with generators $g_i$ for $i\in\mathbb Z$, and let $\sigma$ be the shift, that is, $\sigma(g_i)=g_{i+1}$. Then $\Lambda=\Gamma\rtimes_\sigma\mathbb Z$ is the lamplighter group $C_p\wr\mathbb Z$, and $\G=\Lambda\ltimes \mathbb Z_p$. By Lemma~\ref{lem:structure}, conjugation by $\delta_u^k$ sends $\delta_{g_0}$ to $\delta_{g_k}$.

The group $\Gamma$ is a locally finite $p$-group, that is, every finite subset of $\Gamma$ generates a finite $p$-group. The following fact is well known, see \cite{Pa}.

\begin{lemma}\label{lem:augmentation}
The augmentation ideal $\omega$ of $K\Gamma$ is a nil ideal. Therefore $\omega$ annihilates every simple $K\Gamma$-module.
\end{lemma}

Indeed, every element of $\omega$ lies in the augmentation ideal of $K\Gamma_0$ for a finite $p$-subgroup $\Gamma_0$ of $\Gamma$, and this ideal is nilpotent. Then $\omega\subseteq J(K\Gamma)$, and the radical annihilates every simple module. In other words, every simple $K\Gamma$-module is the trivial module.

\begin{theorem}\label{thm:B}
Let $K$ be a field of characteristic $p>0$ and let $\Lambda=C_p\wr\mathbb Z$ be the lamplighter group acting on $\mathbb Z_p$ through the odometer. Then Conjecture~\ref{conj:Exel} does not hold for $K(\Lambda\ltimes\mathbb Z_p)$. That is, $K(\Lambda\ltimes\mathbb Z_p)$ has a primitive ideal which is not the annihilator of $\Ind_x(V)$ for any unit $x$ and any simple $K\Gamma$-module $V$, where $\Gamma=\bigoplus_{\mathbb Z}C_p$ is the isotropy group at every unit.
\end{theorem}

\begin{proof}
Let $f=\delta_u-\delta_{g_0u}\in K\G$. By Lemma~\ref{lem:augmentation}, every simple $K\Gamma$-module $V$ satisfies $(1-h)V=0$ for every $h\in\Gamma$. Therefore, by Lemma~\ref{lem:annihilate}, $f$ annihilates every module induced from a simple isotropy module.

Now we prove that $1-f$ has no left inverse. Note that $f=(1-\delta_{g_0})\delta_u$. Suppose that $h(1-f)=1$, and write $h=\sum_{k=m}^{M}h_k\delta_u^k$ with $h_k\in K(\Gamma\times \mathbb Z_p)$, $h_m\neq0$ and $h_M\neq0$. By part (b) of Lemma~\ref{lem:structure}, we have that
\[
h_{k}\delta_u^{k}\,(1-\delta_{g_0})\delta_u=h_{k}\,(1-\delta_{g_{k}})\,\delta_u^{k+1}.
\]
Comparing the components of degree $m$ we obtain, as in the proof of Theorem~\ref{thm:A}, that $m=0$ and $h_0=1$. Comparing the components of degree $k$ with $1\le k\le M$, we obtain that $h_k=h_{k-1}(1-\delta_{g_{k-1}})$. Therefore
\[
h_k=(1-\delta_{g_0})(1-\delta_{g_1})\cdots(1-\delta_{g_{k-1}})\qquad\text{for } 1\le k\le M.
\]
Recall that $\delta_{g_i}$ is the constant function with value $g_i$, so $h_k$ is the constant function on $\mathbb Z_p$ with value $(1-g_0)\cdots(1-g_{k-1})\in K\Gamma$. Finally, the component of degree $M+1$ is $-h_M(1-\delta_{g_M})\delta_u^{M+1}$, which must vanish, so the product $(1-g_0)\cdots(1-g_M)$ must be zero in $K\Gamma$. However, if we expand this product, we get the sum of the elements $(-1)^{|S|}\prod_{i\in S}g_i$ over all the subsets $S\subseteq\{0,\dots,M\}$. These elements of $\Gamma$ are pairwise different, because $g_0,\dots,g_M$ are independent generators, and only $S=\emptyset$ gives the identity. So the coefficient of the identity in the product is $1$, and the product is not zero, which is a contradiction. Finally, we conclude with Lemma~\ref{lem:key}.
\end{proof}

The same computation, with the components of $(1-f)h$, shows that $1-f$ has no right inverse either.
 
\begin{remark}
The group algebra $K\Gamma$ is not a left max ring, because $\omega$ is nil but not left T-nilpotent. Indeed, the sequence $1-g_0,1-g_1,\dots$ of elements of $\omega$ satisfies $(1-g_0)(1-g_1)\cdots(1-g_{k-1})\neq0$ for every $k$, by the same argument as in the proof of Theorem~\ref{thm:B}. Note that $\omega=J(K\Gamma)$, since $\omega\subseteq J(K\Gamma)$ and $\omega$ is a maximal ideal, because $K\Gamma/\omega\cong K$. On the other hand, if $S$ is a left max ring, then $J(S)M\neq M$ for every nonzero left $S$-module $M$. Indeed, if $N$ is a maximal submodule of $M$, then $J(S)$ annihilates the simple module $M/N$, so $J(S)M\subseteq N$. By a theorem of Bass, see \cite[Section~23]{La}, this implies that $J(S)$ is left T-nilpotent. Hence $K\Gamma$ is not a left max ring, and this is exactly the hypothesis of \cite[Theorem~8]{St21} that fails. Note also that for the product groupoid $\Gamma\times(\mathbb Z\ltimes \mathbb Z_p)$, which corresponds to $\sigma=\mathrm{id}$ and in which the orbits do not move the isotropy, the analogous element $(1-\delta_{g_0})\delta_u$ is nilpotent, since its $p$-th power is $(1-\delta_{g_0})^p\delta_u^p=0$. Therefore it is the twisting of the isotropy along the orbits that breaks the conjecture.
\end{remark}

Now we show that in this example the algebra is semiprimitive, although the ideal of the elements that annihilate all the modules induced from simple isotropy modules is not zero.

\begin{proposition}\label{prop:J0}
In the situation of Theorem~\ref{thm:B}, we have that $J(K\G)=0$.
\end{proposition}

\begin{proof}
For $n\in\mathbb Z$ and $a\in K(\Gamma\times\mathbb Z_p)$, let $\theta^n(a)=\delta_u^n a\,\delta_u^{-n}$. By part (b) of Lemma~\ref{lem:structure}, we have that $\theta^n(a)(x)=\sigma^n\bigl(a(\tau^{-n}x)\bigr)$ for every $x\in\mathbb Z_p$. Note that each $\theta^n$ is a ring automorphism of $K(\Gamma\times\mathbb Z_p)$, and it preserves $J(K\G)\cap K(\Gamma\times\mathbb Z_p)$, since $J(K\G)$ is an ideal. Now suppose that $J(K\G)\neq 0$. 

The algebra $K\G$ is $\mathbb Z$-graded with homogeneous components $K(\Gamma\times\mathbb Z_p)\delta_u^k$, so by a theorem of Bergman \cite{Be}, $J(K\G)$ is a graded ideal. Hence $J(K\G)$ contains a nonzero homogeneous element $a\delta_u^k$ with $a\in K(\Gamma\times\mathbb Z_p)$, and multiplying on the right by $\delta_u^{-k}$ we get a nonzero element
\[
a=(a\delta_u^k)\delta_u^{-k}\in J(K\G)\cap K(\Gamma\times\mathbb Z_p).
\]

First of all, we modify $a$ to obtain an element of $J(K\G)\cap K(\Gamma\times\mathbb Z_p)$ which is nonzero at every point. To do so, note that $a$ is locally constant and its support $U=\{x\in\mathbb Z_p\mid a(x)\neq 0\}$ is a nonempty clopen subset of $\mathbb Z_p$. As the odometer $\tau$ is minimal, every orbit meets $U$, and therefore the sets $\tau^n(U)$ with $n\in\mathbb Z$ form an open cover of $\mathbb Z_p$. By the compactness of $\mathbb Z_p$, finitely many of them cover $\mathbb Z_p$, and refining this finite cover, we get a clopen partition $\mathbb Z_p=V_1\sqcup\dots\sqcup V_s$ and integers $n_1,\dots,n_s$ such that $V_j\subseteq \tau^{n_j}(U)$ for each $j$. Now let $c_0 \in K \G$ be given by 
\[
c_0=\sum_{j=1}^s 1_{V_j}\,\theta^{n_j}(a),
\]
where $1_{V_j}$ denotes the characteristic function of $\{1\}\times V_j$. It is easy to see that $c_0\in J(K\G)\cap K(\Gamma\times\mathbb Z_p)$. Moreover, for $x\in V_j$ we have that $\tau^{-n_j}x\in U$, so $a(\tau^{-n_j}x)\neq 0$, and since $\sigma^{n_j}$ is an automorphism of $K\Gamma$, we get that
\[
c_0(x)=\sigma^{n_j}\bigl(a(\tau^{-n_j}x)\bigr)\neq 0\qquad\text{for all }x\in\mathbb Z_p.
\]

Now, since $c_0\colon\mathbb Z_p\to K\Gamma$ is locally constant and $\mathbb Z_p$ is compact, $c_0$ takes only finitely many values. Each element of $K\Gamma$ is a finite linear combination of elements of $\Gamma=\bigoplus_{i\in\mathbb Z}C_p$, so it only involves finitely many generators $g_i$. Therefore there is a finite set $E\subseteq\mathbb Z$ such that $c_0(x)\in K\langle g_i\mid i\in E\rangle$ for all $x\in\mathbb Z_p$.

Let $m$ be an integer with $m>\max E-\min E$, and let $c=c_0\delta_u^m\in J(K\G)$. Since $c\in J(K\G)$, the element $1-c$ is invertible in $K\G$. Let us write its inverse as a finite sum $h=\sum_{k}h_k\delta_u^k$ with $h_k\in K(\Gamma\times\mathbb Z_p)$. Using that $\delta_u^k c_0=\theta^k(c_0)\delta_u^k$, the equality $h(1-c)=1$ becomes
\[
\sum_{k}h_k\delta_u^k-\sum_{k}h_k\,\theta^k(c_0)\delta_u^{k+m}=1.
\]
As in the proof of Theorem~\ref{thm:B}, comparing the homogeneous components of lowest degree we get that $h_k=0$ for $k<0$ and $h_0=1$. Then, comparing the components of degree $k\neq 0$ we get that $h_k=h_{k-m}\,\theta^{k-m}(c_0)$. Iterating this recurrence for the multiples of $m$, we obtain that
\[
h_{jm}=c_0\,\theta^m(c_0)\,\theta^{2m}(c_0)\cdots\theta^{(j-1)m}(c_0)\qquad\text{for every }j\geq 1.
\]

Finally, let $x\in\mathbb Z_p$ and note that, for each $i\geq 0$, we have that $\theta^{im}(c_0)(x)=\sigma^{im}\bigl(c_0(\tau^{-im}x)\bigr)$. Since $c_0(\tau^{-im}x)$ is a nonzero element of $K\langle g_l\mid l\in E\rangle$ and $\sigma^{im}(g_l)=g_{l+im}$, the element $\theta^{im}(c_0)(x)$ is a nonzero element of $K\langle g_l\mid l\in E+im\rangle$. By the choice of $m$, we have that $\max(E+im)<\min(E+(i+1)m)$, so the sets $E+im$ with $i\geq 0$ are pairwise disjoint. Note that for every finite set $F\subseteq\mathbb Z$ the group algebra $K\langle g_l\mid l\in F\rangle$ is the tensor product over $K$ of the group algebras $K\langle g_l\rangle$ with $l\in F$. Therefore the product of nonzero elements supported on disjoint sets of tensor factors is a tensor product of nonzero elements, and hence it is not zero. As a consequence, $h_{jm}(x)\neq 0$ for every $j\geq 1$, so $h$ has infinitely many nonzero components, which is a contradiction. Thus $J(K\G)=0$.
\end{proof}

\section{Concluding remarks}\label{sec:final}

In this paper we have seen that Conjecture~\ref{conj:Exel} is false, and that the hypotheses of the theorem of Steinberg cannot be dropped separately. In the first example the isotropy is trivial and the problem comes from the base ring, while in the second one the base ring is a field and the problem comes from the isotropy groups. In both cases the radical of the relevant algebra, which is $J(K[[t]])$ in the first case and $J(K\Gamma)$ in the second one, is not T-nilpotent, and the orbits of the groupoid produce sequences of elements of this radical whose products never vanish. This suggests that the right obstruction is the T-nilpotency of the radicals of the isotropy algebras. Therefore it would be of interest to know whether the conjecture holds when all these radicals are T-nilpotent.

Another natural question is whether Exel's conjecture holds for every ample groupoid over a field of characteristic $0$. Note that our method does not apply in this case. Indeed, over a field of characteristic $0$ that is not algebraic over $\mathbb Q$, every group algebra is semiprimitive by a theorem of Amitsur \cite{Pa}, so the radicals of the isotropy algebras vanish. Our method builds the element $f$ of Lemma~\ref{lem:key} from elements of these radicals, so it gives nothing in this case.

\subsection*{Funding}
This work was supported by the Spanish Ministry of Science, Innovation and Universities under the FPU23/02262 programme and the project PID2024-158993NB-100.

\subsection*{Competing interests}
The author has no competing interests to declare that are relevant to the content of this article.

\subsection*{Author contributions}
Álvaro Otero Sánchez is the only author of this work and was responsible for its conception, the mathematical results, the computations and the writing of the manuscript.

\section*{Declaration of Generative AI and AI-assisted technologies in the manuscript preparation process}
During the preparation of this work the author used generative AI tools to improve the writing of the manuscript and to check the proofs. After using these tools, the author reviewed, verified and edited all the mathematical content, and takes full responsibility for the content of the paper.

\end{document}